\documentclass[11pt,a4paper]{article}
\usepackage[utf8]{inputenc}
\usepackage[T1]{fontenc}
\usepackage{lmodern}
\usepackage{amsmath,amssymb,amsthm}
\usepackage[margin=25mm,top=22mm,bottom=23mm]{geometry}
\usepackage{microtype}
\usepackage{tikz}
\definecolor{deepblue}{RGB}{26,67,93}
\definecolor{teal}{RGB}{0,101,102}
\usepackage[colorlinks=true,linkcolor=deepblue,citecolor=deepblue,urlcolor=deepblue,
  pdftitle={Gapless Determinism: Determination without Predetermination},
  pdfauthor={Pavel Chebotarev}]{hyperref}
\newtheorem{proposition}{Proposition}
\newcommand{\R}{\mathbb R}
\newcommand{\K}{\mathcal K}
\newcommand{\valset}{V_{\K}(X;s,t)}
\newcommand{\past}{D^{-}}
\def\x#1{}

\title{\vspace*{-1.6em}Gapless Determinism:\\[2pt] Determination without Predetermination}
\author{Pavel Chebotarev\thanks{E-mail: \href{mailto:pavel4e@gmail.com}{pavel4e@gmail.com},
  \href{mailto:pavel4e@technion.ac.il}{pavel4e@technion.ac.il}}\\[2pt]
  {\small Department of Mathematics, Technion --- Israel Institute of Technology, Haifa, Israel}}
\date{\vspace*{-1.6em}}

\begin{document}
\maketitle
\begin{abstract}
If the past determines the present at every instant, must tomorrow's
events \emph{already} be fixed today? Not necessarily, even if every
state is fixed in advance. We discuss two models of
\emph{past determination}. In each, two worlds can agree in every
detail through noon yet differ at every later instant. In one model,
no state is fixed even a moment in advance
(\emph{gapless determinism}). In the other, every state is fixed in
advance (\emph{predetermination}). The lead time may vary with the
instant and the history. If one positive lead time works in every
case, \emph{every} lead time does. For certain classes of smooth
motions, the Denjoy--Carleman criterion separates two extremes. The
past either fixes the entire motion or leaves every position
possible at every later instant. Both extremes recur for smooth
signals. One law requires periodicity and the other forbids it.
Every finite record fits both. Yet given the probability
distribution of signals under each law, finite tests can be
arbitrarily reliable. How much of a periodic signal's past fixes its
future? Five minutes if five minutes is a period. Ten if we know
only that some period is at most five minutes. With periodicity
alone, the entire past fixes every future reading. No finite stretch
of it fixes a single one.
\end{abstract}

\section{Every state determined, none in advance}\label{sec:noon}

Laplace looked both ways from the present. He saw the present
state of the universe as an effect of an earlier state and a
cause of a later one~\cite[Ch.~II]{laplace}. Given the laws,
does the past fix the present? Does the present fix the future?

Suppose the first answer is yes at every instant. What follows
about the future?

Laplace imagined an intelligence that could read the entire
future from the laws and the complete state at one instant.
Let us give his demon more and ask for less. With the laws
and the whole history through noon, can it tell us the state
just one second later?

What counts as the state depends on the model. It may include
velocities as well as positions.

A glass of water stands on a table. In our first model the height
of its base above the tabletop is the entire state. Time is continuous.
We allow every continuous motion that keeps the height nonnegative.
The demon observes from outside, so its answers cannot affect the
glass. We grant it exact observations without delay, setting aside
quantum and relativistic constraints.

It is noon. Every reading so far has been zero. Can the demon
already tell us the height at 12:00:01?

No. The law and the record allow the glass to be on the table
then or a centimetre above it.

\medskip
\noindent
Let the demon calculate and speak instantaneously. How long
must it watch to be sure?

With a millionth of a second to go, the answer is still open.
One possibility is the height the demon now observes. There
are others. No interval is too short for a continuous change.

What would settle the question? Give the demon \emph{every}
reading before 12:00:01. By continuity, as the time approaches
12:00:01, the readings approach the height we seek.

Can the demon \emph{ever} tell us the exact height in advance?
No. At any earlier instant, part of the record is still to come,
and the glass still has time to move.

\nopagebreak
\smallskip
\noindent
\emph{The past determines the present, infallibly and without a moment to spare.}

\linespread{.965}\selectfont
\section{Prediction requires determination across a gap}\label{sec:gap}

We keep the glass and tighten the laws. A law here is any
restriction on the possible \emph{histories} of a world.
For the glass, a history is a curve giving its height at every
instant. Give the demon the list of continuous curves now allowed.

At noon the question is still ``How high will the glass be
at 12:00:01?'' We can narrow the gap by asking again at
any later instant before 12:00:01. Each time, the demon knows
the present height and all earlier heights. It can rule out
any curve that disagrees with even one observation.

Does the demon already know enough to answer? The test is simple.
If all the remaining curves agree on the height at 12:00:01, yes.
If even two disagree, no.\footnote{The main text is self-contained.
The \hyperref[sec:proofs]{Appendix} gives definitions and proofs,
starting with this test (Section~\ref{app:gap}), and the exact lead times
for the glass (Section~\ref{app:glass}).}

\subsection{When one centimetre is predictable and zero is not}\label{sec:rivals}

Suppose the laws allow just the four solid curves below.
In all four histories the glass rests on the table through noon.
In one it stays there. In the other three it begins to rise at
different times, reaches one centimetre at 12:00:01 and stays
at that height.

\nopagebreak
\smallskip
{\centering
\begin{tikzpicture}[x=12.25cm,y=1.42cm,font=\small]
  \draw[black!40,densely dotted] (0,1) -- (1,1);
  \draw[black!45,dashed] (1,0) -- (1,1);
  \draw[black!65,line width=.45pt] (.9,-.04) -- (.9,1.12);
  \node[above,inner sep=1.5pt] at (.9,1.12) {0.9\,s};
  \draw[deepblue,line width=1.15pt] (0,0) -- (1,0);
  \foreach \s in {.5,.75,.875}{
    \draw[teal,line width=.95pt] (\s,0) -- (1,1);
    \fill[teal] (\s,0) circle (1.5pt);
  }
  \draw[brown!85!black,line width=1.1pt,dash pattern=on 3pt off 1.8pt]
    (.9375,0) -- (1,1);
  \fill[brown!85!black] (.9375,0) circle (1.5pt);
  \fill[teal] (1,1) circle (1.65pt);
  \fill[deepblue] (1,0) circle (1.65pt);
  \node[below,anchor=north west,inner xsep=0pt] at (0,-.04) {Seconds after noon};
  \foreach \s/\marktime in {.5/{\frac{1}{2}},.75/{\frac{3}{4}},
                             .875/{\frac{7}{8}},.9375/{\frac{15}{16}},1/{1}}
    \node[below,inner sep=2pt] at (\s,-.05) {$\displaystyle\marktime$};
  \node[anchor=west,teal] at (1.008,1) {1\,cm};
  \node[anchor=west,deepblue] at (1.008,0) {0\,cm};
\end{tikzpicture}\par}
\smallskip

\noindent
At noon all four histories fit the observations. The demon
cannot yet answer.

Let us take our observations from the history in which the glass stays on the table through 12:00:01. To predict zero, the demon must rule
out \emph{every} way of reaching one centimetre.

We ask again 0.6 seconds after noon. The height is still zero,
ruling out the earliest rise. At 0.8 seconds the second rise
is out too. By 0.9 seconds all three would have begun. The glass
is still on the table. The demon can predict zero.

Now allow the dashed curve too. Its rise begins $15/16$ of a
second after noon, or 0.9375 seconds. At 0.9 seconds the same
observations now leave both answers open. At 0.95 seconds
the height is still zero and the demon can predict zero again.

Keep adding rises, each starting halfway between the previous
start and 12:00:01 and reaching one centimetre at 12:00:01.
With infinitely many rises, can the demon still predict zero?

\emph{Pick any one rise.} The observations rule it out before 12:00:01.

\emph{Pick any instant before} 12:00:01. A later rise still fits the observations.

So the demon cannot predict zero.

Now follow a rising curve. However late the rise begins, a
positive reading before 12:00:01 rules out the horizontal line.
All remaining curves give one centimetre at 12:00:01.
The demon need not identify the curve to know the height.

\subsection{\emph{Each} rival can be ruled out, yet prediction can fail}\label{sec:each}

Choose an allowed history $X$ and an instant $t$.
A \emph{rival of $X$ at $t$} is any allowed history whose
state at $t$ differs from that of $X$.

Return to the four solid curves and take $X$ to be the
horizontal line. If we ask about noon, $X$ has no rivals.
If we ask about 12:00:01, it has three. At noon all three
still fit the record of $X$. By 0.9 seconds past noon
all three have been ruled out.

The \emph{record} of $X$ through a given time consists of all
its states up to and including that time. We can now define
two properties of a model.

\begin{description}
\item[Past determination.] For every history $X$, every
instant $t$ and \emph{every rival of $X$ at $t$}, there is
an earlier time by which the record of $X$ rules out that rival.

\item[Predetermination.] For every history $X$ and every
instant $t$, there is an earlier time by which the record
of $X$ rules out \emph{every rival of $X$ at $t$}.
\end{description}

Past determination means determination \emph{by} the strict
past, the record of all earlier states. With predetermination
we can omit a final stretch of that record and still be sure.
This is what we mean by \emph{prediction in principle}.\footnote{We
ask what follows from the laws and the record. For logical and
epistemic predictability see Sellars~\cite[pp.~143--144]{sellars}
and Kukla~\cite[p.~132]{kukla}. The demon observes from outside
the system~\cite[pp.~234--235]{rc}.}

Continuity guarantees past determination even where
prediction fails.

With finitely many rivals, past determination suffices for
prediction. If there are no rivals, the laws alone settle the
question. Otherwise, choose for each rival an earlier time by
which it is ruled out. By the latest of those times, all are
ruled out.

\subsection{Predetermination can leave the future open}\label{sec:second}

The \emph{lead time} is the gap between when we ask and the
instant we ask about. It \emph{works} for that instant in a
given history if the laws and the record through the moment we
ask fix the answer.

In Section~\ref{sec:noon} the strict past always suffices,
yet no positive lead time ever works. We call this
\emph{gapless determinism}. The term concerns what fixes the
present. By List and Pivato's criterion~\cite[\S2.2]{listpivato},
the model is indeterministic, since the record through noon
allows more than one future.

Now let the laws allow just the two histories shown below. In one the glass stays on the table forever. In the other it begins to rise at noon.

\nopagebreak
\smallskip
{\centering
\begin{tikzpicture}[x=1cm,y=1cm,font=\small]
  \draw[black!45,dashed] (0,-.12) -- (0,1.35);
  \draw[black!55,densely dotted] (3.2,-.12) -- (3.2,1.35);
  \draw[black!55,densely dotted] (6.4,-.12) -- (6.4,1.35);
  \draw[deepblue,line width=1.1pt] (-2.7,0) -- (7.3,0);
  \draw[teal,line width=1.1pt] (0,0) -- (.064,0)
    plot[domain=.064:7.3,samples=150] (\x,{3*exp(-6.4/\x)});
  \fill[deepblue] (0,0) circle (1.6pt);
  \fill[deepblue] (3.2,0) circle (1.6pt);
  \fill[deepblue] (6.4,0) circle (1.6pt);
  \fill[teal] (3.2,{3*exp(-2)}) circle (1.6pt);
  \fill[teal] (6.4,{3*exp(-1)}) circle (1.6pt);
  \node[below] at (0,-.12) {Noon};
  \node[below] at (3.2,-.12) {Halfway};
  \node[below] at (6.4,-.12) {Chosen instant};
  \node[anchor=west,teal] at (7.3,1.25) {Above the table};
  \node[anchor=west,deepblue] at (7.3,0) {On the table};
\end{tikzpicture}\par}
\smallskip

The curves differ at every instant after noon, even where they appear to coincide.

Choose any instant. Can the demon tell us in advance what the height will be then?

For noon or earlier, the height is zero by law, so any lead time works. For a later instant, ask halfway between noon and that instant. A single observation then identifies the curve.

We have predetermination. Yet at noon the demon cannot predict
a single later height.\footnote{\L ukasiewicz~\cite[pp.~30--32]{lukasiewicz}
observed that an infinite chain of causes of a future event
need never reach back to the present. Here we can go halfway back to noon as often as
we like. For branching with a last common instant see M\"uller
and Placek~\cite[\S4.3, Fig.~3(a)]{mp}.}

\subsection{A lead time for \emph{each} history, but none for \emph{all}}\label{sec:clock}

In Section~\ref{sec:second} half a second worked for 12:00:01 in both histories. Predetermination gives us a lead time for \emph{each} history. Must there be one that works for \emph{all}?

Recall the infinitely many rises in Section~\ref{sec:rivals}.
For 12:00:01 we could predict one centimetre but not zero.

Keep the curves and put a timer beside the glass. It rings just once, at the starting time of one of the possible rises. The glass either begins to rise at the bell or stays on the table forever.

The timer distinguishes time left until the bell from time elapsed since it rang. Its reading is part of the state and fixes all later timer readings.

At noon the demon reads the timer. This leaves the horizontal line and just one rising curve. The demon can already tell us \emph{when} to ask: ``Ask me halfway between the bell and 12:00:01.''

By then the only possible rise would already have begun.
If the glass is still on the table, the height at 12:00:01
will be zero. Otherwise it will be one centimetre.

Can we choose a single time to ask about 12:00:01, whatever
the timer setting?

Pick any earlier time. For some settings the timer will still
be counting down. The demon knows when the bell will ring,
but not whether the glass will rise.

The demon has a moment to spare in \emph{each} history.
No single lead time works for them \emph{all}.

But 12:00:01 is exceptional. Every other instant has a lead
time common to all settings.

For any instant after 12:00:01, ask at 12:00:01. The height never
changes again.

Choose an instant before 12:00:01. Only finitely many bell times
precede it. If none do, the height is zero by law. Otherwise
ask halfway from the last of them to the chosen instant.

Thus we have predetermination (Section~\ref{app:glass}). In
any such model, ask a second in advance. While the answer is
open, wait half the remaining time and ask again. In each
history we need only finitely many questions to reach a lead
time that works.

\subsection{If \emph{one} lead time works everywhere,
\emph{every} lead time does}\label{sec:strong}

We have found a single strategy. What if a single positive
\emph{lead time} works for all histories and all instants?
We call this \emph{strong predetermination}.

\x{->}Suppose one second works. With the record through noon, the demon can predict the state at 12:00:01. Can it take another step forward? Yes, if it can extend the record by predicting all the states in between.

Pick any future instant. A finite number of steps will carry the record past it. And nothing depends on starting at noon.

The record through any instant therefore fixes the entire future.

How early, then, can we ask about the instant we picked? As early as we like. So \emph{every} positive lead works.\x{<-}

What if each \emph{history} has its own lead time
for all instants? Of all the histories that fit
the record through noon, which one should set
the length of our step?

\emph{Any one of them.} As before, the record
through noon fixes every state along that step.
And whatever that record fixes, it fixes for
\emph{all} the histories that fit it. They now
share a longer record, and we can take the same
step again.

What if each \emph{instant} has its own lead time
for all histories? Does the record through noon still
fix the entire future?

Recall the two curves of Section~\ref{sec:second}.
For any instant after noon, asking halfway between
noon and that instant works in both histories.

Half a second works for 12:00:01. Why can't the demon
take two such steps from noon?

For the \emph{second} step, the height at the halfway
mark is part of the record. For the \emph{first}, it
is the very thing the demon must predict. And at noon
both curves still fit the record.

\medskip
\noindent
Can we predict \emph{each state} a little in advance?
Predetermination says yes. Can we predict a little way
ahead \emph{from each instant}? At noon no step is
short enough.

If each \emph{record} allows a step of its own, how far
can we see? Steps of half a second, a quarter, an eighth,
and so on would never take us past the first second.

Assume past determination. Any two histories that share
a past but later differ have a \emph{noon} of their own
--- the end of their common past. They still agree at
noon, for any difference then would imply an earlier
one. Yet no step from noon is possible. It would extend
their common past beyond noon.

So if every record fixes \emph{some} stretch ahead,
it fixes the \emph{entire} future
(Proposition~\ref{prop:gap}).

\subsection{How early can we stop recording?}\label{sec:record}

We began with two questions. Strong predetermination puts a
third between them.\footnote{Section~\ref{app:gap} reduces five
questions to these three using the framework of List and
Pivato~\cite[\S3.2]{listpivato}.}

\smallskip
\noindent
\hspace*{\parindent}\emph{Does the past always fix the present?}\\
\hspace*{\parindent}\emph{Does the past always fix the entire future?}\\
\hspace*{\parindent}\emph{Does the present alone always fix the entire future?}
\smallskip

Why this order? If the present suffices, so does the record.
If the record always suffices, end it a second before noon.
It lies wholly before noon yet fixes the state at noon and all
that follows.

Can the first two answers be yes and the third no? Allow any
continuous motion of the glass that repeats every five minutes.
Its height at noon fixes its height at 12:05. What about 12:01?
The noon reading leaves that open. With the record, we look
up the height at 11:56.\footnote{Swinburne~\cite[p.~155]{swinburne}
distinguishes sufficient conditions at \emph{some} earlier
instant from those at \emph{every} earlier instant.
Sapire~\cite[p.~480]{sapire} considers five-minute steps.
Here we use the record \emph{through} the earlier instant.}

Our three questions have the same answers in
Sections~\ref{sec:noon} and~\ref{sec:second}. In both models the
past fixes the present, yet at noon even the whole record
leaves every later height open.

Can we omit a \emph{final stretch} of the past and still fix
the present?\footnote{At the other end, can we discard everything before some
date and still fix the future? See Section~\ref{sec:closing}.}

With all continuous motions allowed, never. With just the two
curves, always.

\medskip
\noindent
Recall the demon's two half-second steps. The first failed.
What made the second possible?

The rise could begin only at noon. Now allow it to begin
half a second later as well. The delayed curve agrees with
the horizontal line through the halfway mark. At 12:00:01
they differ.

Even the second step can now fail.

If the laws allow all time shifts, we can move any such
failure to any instant by shifting both histories together.
So a lead that works for all histories at one instant works
at every instant.

\section{One law, one past, many futures}\label{sec:demon}

Read the two curves of Section~\ref{sec:second} as motions of a
pointer on a scale from zero to one. Its position is the
entire state of this world.

Can we prescribe one velocity at each position, regardless
of time, and still allow both motions?

Use only the rising curve. Make a table with two columns,
position and velocity. The height of the curve gives the
position and its slope gives the velocity.\footnote{The rising
curve is given by~\eqref{eq:departure} in Section~\ref{app:glass}.
Its slope is calculated in the proof of Proposition~\ref{prop:wait}.}

Could one position get two entries? Look at the rising curve
at noon. Its tangent is still horizontal. At that instant the
pointer has zero velocity in both motions.

After noon the curve keeps rising, even beyond the drawing.
It approaches one without ever reaching it. Each intermediate
position occurs just once.

At the top of the scale we enter zero, the limiting velocity
as the pointer approaches one.

Now put the drawing away. The table gives the only law.
\emph{At every instant the pointer must have the velocity
listed for its present position.}

The table prescribes zero velocity at zero, so it allows the
horizontal line. But if the pointer is at zero at noon, must
it stay there for even a moment?

No. The rising curve obeys the very law we built from it.
At every later instant the pointer
is above zero, moving at the prescribed velocity.

These two motions describe worlds that agree in every detail
through noon.\footnote{Two worlds
agree here if their states coincide at each instant in question.
For comparisons of histories see Montague~\cite{montague}.
Earman~\cite[Ch.~II, \S9]{earman} distinguishes the regions compared.
Halvorson, Manchak and Weatherall~\cite[\S1]{hmw} examine what counts
as agreement. For unique continuation of a world's qualitative
history see Sattig~\cite[\S I]{sattig}.}
Yet in one of them the pointer \emph{starts} at noon.
Isn't that a difference at noon?

By an \emph{elementary event} we mean the state of the whole
world at one instant. At noon the pointer is at zero in both
worlds. To call noon its \emph{last} instant at zero is already
to say something about the future.

Only two futures? Delay the rise by an hour or a year.
The table never mentions the time.

The full list of allowed motions consists of all time shifts
of the rising curve and the two constant histories, at zero
and at one (Proposition~\ref{prop:wait}).

Each motion has a velocity everywhere, so it is continuous.
We have past determination.

In Section~\ref{sec:clock} the timer fixed when the glass
could rise. Here any starting time will do.

Suppose the pointer stays at zero. Can the demon predict zero
at 12:00:01? No. Pick any earlier instant. A departure between
that instant and 12:00:01 still fits the record.

So predetermination fails. Are we back to the gapless
determinism of Section~\ref{sec:noon}?

No. \emph{Once in motion, the pointer is its own clock.}
Plot a reading strictly between zero and one at the time it
was taken. Slide the rising curve horizontally until it passes
through that point. Only one shift works, since the curve reaches
that height just once. We can now read off when the pointer
left zero and where it will be at any later instant.

At the top of the scale the pointer must stay put. The table
allows no backward motion.

A past of zeros leaves the next second open. One positive
reading fixes the entire future.

\subsection{Can memory make the present determine the future?}\label{sec:memory}

Did we leave something out of the pointer's state?

A photograph shows a pendulum at the bottom of its swing.
Which way is it going? A brief record gives us its velocity.
For an ideal pendulum of known length in a known gravitational
field, position and velocity together fix the future motion.

For our pointer a single photograph would tell us more.
We could even look up its velocity in the table.

Yet compare the pointer that leaves zero at noon with the
one that stays there forever. Even their \emph{entire records}
through noon agree.

Recall the glass whose motion repeats every five minutes
(Section~\ref{sec:record}). Its height at noon left the height
at 12:01 open. Give it five minutes of memory and the entire
future is fixed.

When does memory suffice? Keep the laws fixed. Allow the
present state to include information from the record so far.
We seek a rule of \emph{deterministic evolution}. Given the
enlarged state now, the rule must tell us what it will be after
any specified time.

If such a rule exists, histories that agree through noon give
the same enlarged state at noon and hence the same future.
Since noon was arbitrary, we have strong predetermination.

Conversely, given strong predetermination, take the record
itself, including its end time, as the state. To advance it
by an hour, append the first hour of its unique continuation
(Proposition~\ref{prop:semiflow}). This may take infinite memory.

\medskip
\noindent
We could recover the pendulum's velocity from its past positions.
Could we recover the timer setting in Section~\ref{sec:clock}
from the past heights of the glass?

A glass that has never moved fits every setting. The timer
can give us information that no amount of memory could supply.

Once in motion, the pointer tells us when it started. Can a
timer tell us in advance when it \emph{might} start?

Put the timer beside the pointer. The two readings now form the
state. The bell rings once, at any time.

Keep the velocity table and add one rule. The pointer either
stays at zero forever or starts to rise at the bell. In the
latter case the rising curve of Section~\ref{sec:second} simply
shifts to the new starting time.\footnote{The timer never repeats a reading, so no state
recurs \emph{within} a history. Yet the state at the bell has
two possible futures. Kukla~\cite[pp.~142--143]{kukla78} fits
deterministic rules to a single history in which no state recurs.
Dieks~\cite[pp.~125--129]{dieks} asks how we could learn the
rules in time to predict. Kukla~\cite[pp.~131--132]{kukla} asks
what we could deduce if we knew them. Here we fix the laws
first and compare the histories they allow.}

One timer reading fixes the time of the bell and all later
timer readings. Up to and including the bell, the pointer
reads zero by law. For any later instant, look halfway from
the bell to that instant. We learn when the bell rang and
whether the pointer has moved.

We have predetermination again.

In Section~\ref{sec:clock} only 12:00:01 lacked a lead time
common to all histories. Here \emph{no} instant has one.
Choose any instant and any earlier time to ask. The bell
can ring between them, so when we ask, both possibilities
may still be open.

Even before the bell we know the pointer's whole course
\emph{if it moves}. Will it move at all? That one open question
prevents the record through the bell from fixing \emph{any}
later state in full.\footnote{Sapire~\cite[pp.~481--482]{sapire}
argues from simplicity against such a break in the determination
of whole states. Sobel~\cite[pp.~93--95]{sobel} points out that
parts may still have earlier causes. Here even smooth histories
and laws invariant under time shifts allow the break
(Section~\ref{app:glass}).}

\subsection{Smoothness alone allows any later position}\label{sec:rates}

Remove the timer and its rule. Keep the velocity table.
Suppose the pointer starts to move at noon. Its velocity
then is zero. What about its acceleration?

Zero too. And the rate of change of its acceleration? Again zero.

Every motion allowed by the table is \emph{smooth}. We can take
rates of change again and again, and they all vary continuously.
Since the pointer was at rest before noon, all these rates
are still zero at noon.

Once the pointer was moving, a single reading fixed its entire
future. How much of that predictive power came from smoothness
alone?

Discard the table. On an unbounded scale allow \emph{every}
smooth motion. Call a motion a \emph{bump} if it is zero outside
some finite interval but not everywhere.

Pick any instant after noon. Picture a smooth bump entirely
after noon, peaking at that instant. At each end it meets the
zero line with all rates zero (Proposition~\ref{prop:smooth}).

Take any motion that fits the record through noon. Add or
subtract a bump of the right height to put the pointer anywhere
at the chosen instant. The record stays intact.

What could rule out such bumps? Take a motion and list its
greatest speed, the greatest magnitude of its acceleration,
and so on over the hour after noon. On every finite interval
we now limit how fast the entries may grow \emph{down the
list}. This sets no common speed limit.

For the families in Proposition~\ref{prop:dc}, with no further
restrictions, the Denjoy--Carleman criterion tells us whether
any bump is allowed.

If even one is allowed, we can add or subtract copies of any
height and width wherever we wish. Every later position remains
possible. We have gapless determinism.

And if no bump is allowed? The velocity table ruled out bumps
too. The pointer could never come back down. Yet its future
could be open.

With the growth bounds alone we may subtract motions,
reverse time and multiply readings point by point. The table
would not even let us reverse a rise.

\medskip
\noindent
Suppose two motions agree through noon but differ at some
later instant, say 12:00:01. Take their difference. It is
zero through noon. Reflect its graph about the vertical line
at 12:00:01. The reflection is zero from 12:00:02 onwards.

Multiply the two readings at each instant. Outside those two
seconds one factor is always zero. Halfway through, the factors
are equal and nonzero. Their product is positive. \emph{A bump!}

The drawing uses the rise of Section~\ref{sec:second} as the
difference, scaled to equal 1 at 12:00:01.

\nopagebreak
\smallskip
{\centering
\begin{tikzpicture}[x=3.61cm,y=.90cm,font=\small,
  trace/.style={line width=1.12pt,line cap=round,line join=round}]
  \path[fill=teal!12] (0,0) -- plot[domain=.05:1.95,samples=129]
    (\x,{exp(2-2/(\x*(2-\x)))}) -- (2,0) -- cycle;
  \foreach \u in {0,2} {
    \draw[black!40,densely dotted] (\u,-.08) -- (\u,6.25);
  }
  \draw[black!55,densely dashed] (1,-.08) -- (1,6.25);
  \foreach \level/\word in {4.5/Difference,2.25/Reflection,0/Product} {
    \begin{scope}[shift={(0,\level)}]
      \node[anchor=east,inner sep=0pt] at (-.82,.5) {\word};
      \draw[black!45,line width=.4pt] (-.56,0) -- (2.56,0);
      \draw[black!40,densely dotted] (-.56,1) -- (1,1);
      \foreach \v in {0,1}
        \node[anchor=east,font=\footnotesize] at (-.56,\v) {\v};
    \end{scope}
  }
  \begin{scope}[shift={(0,4.5)}]
    \draw[trace,deepblue] (-.56,0) -- (.05,0)
      plot[domain=.05:2.56,samples=160] (\x,{exp(1-1/\x)});
    \fill[deepblue] (1,1) circle (2pt) (0,0) circle (1.5pt);
  \end{scope}
  \begin{scope}[shift={(0,2.25)}]
    \draw[trace,teal] (2.56,0) -- (1.95,0)
      plot[domain=.05:2.56,samples=160] ({2-\x},{exp(1-1/\x)});
    \fill[teal] (1,1) circle (2pt) (2,0) circle (1.5pt);
  \end{scope}
  \draw[trace,deepblue] (-.56,0) -- (.05,0)
    plot[domain=.05:1.95,samples=129] (\x,{exp(2-2/(\x*(2-\x)))})
    -- (2.56,0);
  \fill[deepblue] (1,1) circle (2pt) (0,0) circle (1.5pt) (2,0) circle (1.5pt);
  \foreach \u/\tagtime in {0/Noon,1/{12:00:01},2/{12:00:02}}
    \node[below,inner sep=3pt] at (\u,-.03) {\tagtime};
\end{tikzpicture}\par}
\smallskip

\noindent
Thus if bumps are forbidden, two motions that agree through
noon agree forever. We have strong predetermination. The
Denjoy--Carleman theorem gives more. The position and all
the rates at one instant fix the entire motion.\footnote{For
an analogue in spacetime using analytic fields see Chen and
Fritz~\cite[\S4]{chenfritz}.}

\linespread{1}\selectfont
\pagebreak
\section{\emph{Determined} need not mean \emph{already determined}}\label{sec:meaning}

\subsection{Recovery can succeed where prediction fails}

Suppose the reading at 12:00:01 is missing. All the others are zero.

To \emph{recover} the missing value, does the demon need to know
whether the growth bounds of Section~\ref{sec:rates} allow bumps?

No. By continuity, the zeros just after 12:00:01 tell us that
the missing reading was zero too.\footnote{In a broader usage one
can even predict the suit of a card already dealt face down
(Forster~\cite[p.~405]{companion}). Here we reserve
\emph{prediction} for a conclusion available in advance.}

Discard all later readings. The earlier ones still suffice.
But they run right up to 12:00:01.

Could the demon have \emph{predicted} zero from the law and
the record through noon?

If bumps are forbidden, yes. The record has only one possible
continuation. Since the pointer can stay at zero, it must.

If bumps are allowed, no. A bump can begin after noon and peak at
12:00:01. The rise can fit into any gap.\footnote{The obstacle is
\emph{ontic}. The laws allow different futures for exactly
the same past. Whether a unique answer could be computed in
time is a separate question~\cite{popper1950,bishop2003}.}

At noon, part of the \emph{past} of 12:00:01 still lies ahead.

\subsection{Fixed in advance, yet open when deliberation begins}

Suppose I begin to deliberate at noon and decide at one.
The past of my decision includes my deliberation.

Consider two histories allowed by the same laws. My decision
at one is \emph{yes} in the first and \emph{no} in the
second.\footnote{We assume the outcomes can be told apart at one.
On instantaneous descriptions see Richardson~\cite[pp.~61--62]{richardson}
and Levi~\cite[pp.~410--413]{levi}.}

Under past determination the histories must differ
\emph{before I decide}. Otherwise the same past would allow
two different presents.

Must they differ \emph{before I begin to deliberate}?

With strong predetermination, yes. Stop the record a minute
before noon. It already fixes my decision.\footnote{The determinism
assumed in van Inwagen's Consequence Argument~\cite[p.~65]{vaninwagen}
goes further. The laws and the state of the world at that
earlier instant suffice.}

With predetermination alone, no. Suppose the laws allow just
these two histories. Like the curves in Section~\ref{sec:second},
they agree in every detail through noon and differ at every
later instant.

At noon both answers fit the record. The outcome is
\emph{open at noon}.\footnote{Richardson~\cite[pp.~47--49]{richardson}
distinguishes a future event's being determinate when it occurs
from its being determined now. On earlier sufficient conditions
and open alternatives see Kane~\cite[pp.~5--7]{kane}.}

At half past twelve I am still deliberating. Yet the record
already singles out one history and with it my answer.\footnote{My
decision may still depend on how I weigh the reasons in the
remaining half hour.}

Indeed, pick any instant after noon. The histories already
differ halfway back to noon.

Here every state is fixed in advance. Yet noon is the
\emph{last} instant at which the answer is open. There is
no \emph{first} instant at which it is fixed.

Suppose I can choose freely only if I could make a different
choice at the very same instant, with the laws and the entire
past unchanged.

That would make the instant of choice the \emph{first} instant
at which two histories differ. Past determination alone rules
this out (Proposition~\ref{prop:cohesion}). Move the act of
choice back and the argument goes with it.

Even \emph{gapless determinism} rules out freedom in this sense.\footnote{Could
the choice instead lie at the \emph{last common moment}?
In Belnap's framework~\cite[pp.~790--791]{belnap}, histories
that share a later moment must belong to the same choice at
noon. Our two histories share no later moment, so they may
belong to different choices at noon. Whether I control which
course is taken is a further question.}

\section{Predetermination can elude finite observation}\label{sec:observation}

So far we have given the demon the laws. Could it learn from a
finite record whether the entire past fixes the future?

Drop the growth bounds of Section~\ref{sec:rates}. Call any
smooth motion of the pointer a \emph{signal}.

A signal is \emph{periodic} if some fixed step back in time
leaves the reading unchanged wherever we start. The length of
that step is a \emph{period}. For a constant signal any step will do.

One law allows exactly the periodic signals. The other allows
exactly the rest.\footnote{These laws constrain whole histories.
On laws beyond the time evolution of states see Adlam~\cite{adlam}.}
As we shall see, the entire past fixes every future reading
under the first law and none under the second.

\emph{Can a century of exact readings tell us which law holds?}

Suppose the century ends at noon and every reading is zero.
The signal might be zero for all time, or zero except for one
upward pulse this evening, peaking at six.

Would it help if the pointer moved? Take any century of a smooth
signal. Let it fade smoothly to zero on either side. Add one last
pulse, then silence forever. A periodic signal would repeat it.

Now repeat the whole stretch in both directions, leaving silence
at each end for a smooth join.

Watch long enough and we can rule out at least one of these
\emph{signals}. To rule out a \emph{law} we must rule out
\emph{every} signal it allows. Any longer finite record fits a
fresh pair.

\emph{Could we identify the law with at most a $1\%$ risk of error
either way?}\footnote{On
evidence compatible with both theories see
Douven~\cite[pp.~297--298]{companion} and Werndl~\cite{werndl2009}.
On simplicity and explanatory power see Kukla~\cite[pp.~157--160, 169]{kukla94}.}

Suppose we know the probability distribution over signals
under each law.

\emph{Fix the interval first.} Take our century ending at noon.
Give the zero signal a $99\%$ chance under the periodic law and
the single pulse a $99\%$ chance under the other.

Our rule must give the same verdict on identical records.
On a record of zeros the risk under the law it rejects is at least
$99\%$. Whatever interval we choose, the pulse can come later.

\emph{Give us those same distributions first.} Now we know when
to look. At six, is the pointer above a mark halfway between
zero and the peak? If so, choose the nonperiodic law. Otherwise
choose the periodic one. We are right on both signals, so the
risk is at most $1\%$ under either law.

A single reading at six has told us more than a century of
exact observations.

What if no single signal is likely? Our mark separates two
\emph{families}. If the reading at six has a $99\%$ chance of
falling below it under the periodic law and a $99\%$ chance of
falling above it under the other, the risk is \emph{again} at
most $1\%$.

And if one question will not do? Pick one signal of each kind.
Where they differ, a mark midway between the readings separates
many pairs at once, since both readings can vary a little.

By Proposition~\ref{prop:test} we can set aside as little probability
as we please on each side. A finite list of questions separates
the remaining families even with small measurement errors.\footnote{On detecting periodicity in binary
sequences see Belot~\cite{belot} and Huttegger~\cite[p.~385]{huttegger}.}

Any two signals from opposite families differ on at least one
answer. The question may depend on the pair. The list does not.
Only the signals left out can mislead us.

For \emph{each} pair of distributions some finite interval
suffices. None works for \emph{all}.

What if we must decide by noon? Even an entire past of zeros
allows a single pulse at six.

We used the reading at six to judge the law. Set probabilities
aside and reverse the question.

\emph{Given the law and the entire record through noon, can the
demon predict the reading at six?}

Suppose the law requires periodicity. In Section~\ref{sec:record}
we knew the period. Here we do not. Could two signals with
different periods agree through noon yet differ at six?

For each signal take a whole number of its periods as a step.
Make it longer than six hours.

Start at six on either signal. Take its step back. We are now
before noon, so we can switch to the other signal without
changing the reading. Take that signal's step back.

Neither step changes the reading. Both routes use the same
steps in opposite orders and end at the same instant in the
common past. So the readings at six agree.

\nopagebreak
With long enough steps this works for any future instant.
We have strong predetermination.

Now forbid periodicity. A bump can set any one future reading
without changing the past (Section~\ref{sec:rates}). Then let the signal fade
smoothly to zero. One last pulse rules out periodicity.

By continuity the past fixes the present. It fixes no later
reading. We have gapless determinism.

Both laws fit every finite record (Proposition~\ref{prop:records}).\footnote{In this sense
predetermination can transcend observation, in the spirit of
Suppes~\cite{suppes1984,suppes1993}. See also Loewer~\cite[pp.~333--334]{companion}.}
Even an entire past of zeros fits both.\footnote{As Russell~\cite[pp.~22--23]{russell1913}
observed, rival laws can fit the entire past.}

If periodicity is required, the silence must last forever.

If periodicity is forbidden, the silence must end. Yet every
reading at six this evening remains possible, including zero.

We can predict that the silence will end without being able
to predict a single future reading.

\section{The whole past can leave the next second open}\label{sec:closing}

Suppose the demon knows that the signal is periodic. In
Section~\ref{sec:observation} we took just two steps back to
compare two signals. Both steps were finite.
\emph{Why might the demon need an infinite record?}

Give the demon the noon reading and all its rates of change.
All are zero. A brief smooth pulse peaking at six every evening
fits these data.

Now add yesterday's reading at six. Zero again. That rules out
the daily pulse.

A century of zeros? A pulse at six this evening could recur
once every two centuries.

\emph{Each} rival of the zero signal at six must have shown
a nonzero reading before noon. No starting date rules them
\emph{all} out. The previous pulse can always come earlier.\footnote{Compare
Section~\ref{sec:each}. There the question was when to stop
recording. Here it is when to start.}

Take \emph{any} finite record ending at noon. Choose a later
instant and any reading you like. Extend the record smoothly to
that point (Section~\ref{sec:rates}). Only now impose periodicity.
The \emph{longer} record is still finite, so it too fits a periodic
signal (Section~\ref{sec:observation}).

The entire past fixes every future reading. No finite stretch
of it fixes a single one.

How far ahead we can see and how far back we must look are
different questions. If the bounds in Section~\ref{sec:rates}
exclude bumps, any brief record will do.
With a known five-minute period (Section~\ref{sec:record}),
five minutes suffice. If we know only that some period is at most
five minutes, we may need ten, but never more
(Section~\ref{app:data}). With periodicity alone, no finite record suffices.\footnote{For Sebens~\cite[pp.~4--5]{sebens}
any preceding interval, however short, must fix the future.
For Builes and Impagnatiello's \emph{Near Markovian
Determination}~\cite{builes} it must fix whatever the entire past fixes.}

For the glass in Section~\ref{sec:noon} we could start recording
as late as we liked, but we could not stop early. For the periodic
signal we can stop as early as we like, but no starting date
is early enough.

\medskip
\noindent
Give Laplace's demon the whole past. Can even Newton's laws
leave the next second open?

A particle has rested atop Norton's dome~\cite{norton2008}
through noon. Will it still be there at 12:00:01?

The demon cannot tell. On this idealized surface Newton's laws
allow the particle to stay there forever or to start sliding after
any wait, without a push
(Section~\ref{app:evolution}).\footnote{On the absence of a first instant of motion see
Norton~\cite[p.~11]{norton2003}. For a formal analysis see
Antoszek~\cite[\S7]{antoszek}.}

In Section~\ref{sec:demon} the law prescribed the pointer's
velocity at each position. Here it prescribes the particle's
acceleration down the slope. Again the waiting time is left open.

Both parts of the state, position and velocity, vary continuously.
We have \emph{past determination}.

\medskip
\noindent
It is noon again. The glass has been on the table all along.
We turn to the demon.

``Can you tell us \emph{now} how high the glass will be
at 12:00:01?''

Allow all continuous motions (Section~\ref{sec:noon}) or just
two (Section~\ref{sec:second}). Either way, ``Not yet.''

``Will you know \emph{before then}?''

Under the first law the answer is ``No. I must wait until
12:00:01.'' We have \emph{gapless determinism}.

Under the second it is ``Yes. Ask me again in half a second.''
We have \emph{predetermination}.

The two worlds of Section~\ref{sec:second} agree in every detail
through noon, then differ at every instant.

\nopagebreak
\smallskip
\noindent
\emph{Every state in both worlds is fixed in advance.
At noon, not a single later state is fixed.}

\pagebreak
\appendix
\small
\section{Definitions and proofs}\label{sec:proofs}

\subsection{A uniform lead is equivalent to unique continuation}\label{app:gap}

Let $S$ be the state space. The laws select a nonempty class
$\K\subseteq S^{\R}$ of histories. Unless otherwise specified,
$X,Y\in\K$ and $s,t\in\R$. Write $X\equiv_sY$ if $X(u)=Y(u)$ for
all $u\le s$.

Given the record of $X$ through $s$, the set of possible states at $t>s$ is
\[
 \valset=\{Y(t):Y\in\K,\ Y\equiv_sX\}.
\]
The rivals of $X$ at $t$ form the set
$\mathcal R_t(X)=\{Y\in\K:Y(t)\ne X(t)\}$. A lead $h>0$ works
at $(X,t)$, written $A_h(X,t)$, if the record of $X$ through
$t-h$ fixes the state at $t$. Since $X$ itself fits the record,
\[
 A_h(X,t)\ \Longleftrightarrow\ V_{\K}(X;t-h,t)=\{X(t)\}
 \ \Longleftrightarrow\ \forall Y\in\mathcal R_t(X)\quad X\not\equiv_{t-h}Y .
\]
Thus $A_h(X,t)$ depends on $X$ only through its record up to
and including $t-h$. The dependence on $\K$ is implicit here
and in the gaps defined below.

What may the choice of $h$ depend on? The conditions of
Section~\ref{sec:gap} differ in just this respect.
\begin{align*}
 \text{Past determination }(\past)
  &\quad \forall X,t\ \ \forall Y\in\mathcal R_t(X)\ \ \exists h>0
              \quad X\not\equiv_{t-h}Y,\\
 \text{Predetermination}
  &\quad \forall X,t\ \ \exists h>0\quad A_h(X,t),\\
 \text{Uniformity over histories}
  &\quad \forall t\ \ \exists h>0\ \ \forall X\quad A_h(X,t),\\
 \text{Strong predetermination}
  &\quad \exists h>0\ \ \forall X,t\quad A_h(X,t).
\end{align*}
Each successive condition implies the preceding one.

\begin{proposition}[No first disagreement]\label{prop:cohesion}
Past determination holds if and only if no two histories have a first
instant of disagreement. Equivalently, for every $t$, agreement on
$(-\infty,t)$ implies agreement at $t$. If $S$ is Hausdorff, left
continuity of all histories suffices.
\end{proposition}
\begin{proof}
For a rival $Y$ of $X$ at $t$, the condition $X\not\equiv_{t-h}Y$
for some $h>0$ amounts to $X(u)\ne Y(u)$ for some $u<t$.
Thus $\past$ says exactly that every disagreement has an earlier
one. For left-continuous histories in a Hausdorff space, agreement
before $t$ gives $X(t)=Y(t)$ by uniqueness of the left limit.
\end{proof}

\noindent\textbf{Past, present and future.}\quad
At $t$ put $P=(-\infty,t)$, $N=\{t\}$ and $F=(t,\infty)$.
Write $A\to B$ if agreement on $A$ implies agreement on $B$.
Using whole parts, we have five forward implications to test.
\[
 P\to N,\qquad N\to F,\qquad P\to F,\qquad P\cup N\to F,\qquad P\to N\cup F.
\]
Only the third skips the present. At a single cut the last is
equivalent to the first and fourth together. Require each in
turn at \emph{every} cut. The first is $\past$. The last three
are equivalent to unique continuation. Indeed, $P\cup N\to F$
at any earlier cut gives $P\to N\cup F$ at $t$. The rest follows
by inclusion. Determination by the present state alone ($N\to F$) implies unique
continuation, which implies $\past$. Neither converse holds
(Sections~\ref{sec:record} and~\ref{sec:noon}, respectively).

A shorter lead gives a longer record. Thus $A_h(X,t)$ implies
$A_k(X,t)$ for $0<k<h$. Under $\past$, if $\mathcal R_t(X)$ is finite
and nonempty, choose for each rival $Y$ a lead $h_Y>0$ that rules
it out. Then $\min_Y h_Y$ rules out all rivals. With no rivals
every positive lead works.

Under $\past$ define the local and uniform gaps in $[0,+\infty]$ by
\[
 g_X(t)=\sup\bigl(\{0\}\cup\{h>0:A_h(X,t)\}\bigr),\qquad
 G(\K)=\inf_{X\in\K,\,t\in\R}g_X(t).
\]
A lead $h$ works if $0<h<g_X(t)$ and fails if $h>g_X(t)$.
At a finite positive endpoint either is possible
(Section~\ref{app:glass}).
Predetermination means that $g_X(t)>0$ everywhere.
Determination is \emph{gapless} at $(X,t)$ if $g_X(t)=0$, and we
have \emph{gapless determinism} if $g_X(t)=0$ everywhere.

\begin{proposition}[The uniform gap]\label{prop:gap}
Each condition below is equivalent to strong predetermination.
\begin{align*}
 \text{A common lead within each history}\quad
   &\forall X\ \exists h>0\ \forall t\quad A_h(X,t),\\
 \text{Unique continuation}\quad
   &\forall s,X,Y\quad (X\equiv_sY\Rightarrow X=Y).
\end{align*}
Under $\past$, one can equivalently require local uniqueness to the right,
\[
 \forall X,s\ \exists d>0\ \forall Y\quad
 (X\equiv_sY\Rightarrow X\equiv_{s+d}Y).
\]
The equivalence still holds if $d$ may depend on $Y$ as well.
Under $\past$, $G(\K)\in\{0,+\infty\}$. If $\K$ is translation invariant, a lead
that works for all histories at one instant works everywhere.
\end{proposition}
\begin{proof}
Strong predetermination gives a common lead within each history.
Now suppose each $X$ has its own lead $h=h(X)>0$ for all instants.
Let $X\equiv_sY$. For $s<t\le s+h$ we have $t-h\le s$, so
$X\equiv_{t-h}Y$ and $A_h(X,t)$ gives $X(t)=Y(t)$. Thus
$X\equiv_{s+h}Y$. Since $h$ depends only on $X$, we can repeat
the step indefinitely.

Unique continuation makes every positive lead work and gives
local uniqueness for any $d>0$. Conversely, assume $\past$ and
local uniqueness with $d=d(X,Y,s)>0$.
If $X\equiv_sY$ but $X\ne Y$, put $b=\inf\{u:X(u)\ne Y(u)\}$.
Then $b\ge s$ and $\past$ gives $X\equiv_bY$. Local uniqueness
extends their agreement beyond $b$, a contradiction.

If $G(\K)>0$, any $0<h<G(\K)$ works everywhere, so all positive
leads work and $G(\K)=+\infty$.

Finally, let $\K$ be translation invariant and let $h>0$ work
for all histories at $t_0$. If $X\equiv_{t-h}Y$, the translates
$X(\cdot+t-t_0)$ and $Y(\cdot+t-t_0)$ agree through $t_0-h$,
hence at $t_0$. Thus $X(t)=Y(t)$.
\end{proof}

\noindent\textbf{Corollary. How many histories suffice?}\quad
\emph{A failure of strong predetermination is witnessed by two
histories. Under $\past$, a failure of predetermination is
witnessed by a countably infinite subfamily, never by a finite one.}
\begin{proof}
Use the two histories violating unique continuation.
For the second assertion, if predetermination fails at $(X,t)$,
choose for each $n\ge1$ a rival $Y_n$ with $Y_n\equiv_{t-1/n}X$.
In the class consisting of $X$ and the $Y_n$, every positive
lead still fails at $(X,t)$. Every nonempty finite subclass inherits
$\past$ and hence has predetermination by the finite-rival
argument above.
\end{proof}

\noindent\textbf{Sapire's argument.}\quad
Sapire~\cite[pp.~476--479]{sapire} asks when determination of
each state by \emph{some} earlier state implies determination
by \emph{every} earlier state. To apply his argument, take
the record itself as the state (Section~\ref{app:state}).
Fix $X$. For $s<t$, write $s\mathrel{D}t$ if
$X\equiv_sY\Rightarrow X\equiv_tY$ for every $Y$.
Transitivity (I) is immediate.
So is contiguity (II), since $s\mathrel{D}t$ and $s<u<t$ imply both
$s\mathrel{D}u$ and $u\mathrel{D}t$.
Suppose a lead $h>0$ works at every instant along $X$.
The first step in the proof of Proposition~\ref{prop:gap}
gives $(t-h)\mathrel{D}t$ for every $t$.
Thus each state has an earlier determinant (P$''$), and any link
can be extended backwards in steps of $h$ beyond any prescribed
time (III). Sapire's conclusion (C$'$) now gives $s\mathrel{D}t$ for
all $s<t$. The key step is from fixing a single value at $t$ to
fixing the record through $t$.

\subsection{A timer can restore predetermination}\label{app:glass}

\noindent\textbf{Continuity alone (Section~\ref{sec:noon}).}
Let $\K=C(\R,[0,\infty))$. Fix $s<t$ and $b\ge0$. Follow $X$
through $s$, join $(s,X(s))$ to $(t,b)$ by a straight line,
then stay at $b$. This gives an allowed history for every $b$, so
$\valset=[0,\infty)$. Continuity gives $\past$ by
Proposition~\ref{prop:cohesion}, yet $g_X(t)=0$ everywhere.

\smallskip\noindent\textbf{Rises ending at one centimetre (Section~\ref{sec:rivals}).}
Measure time in seconds from noon and height in centimetres.
Let $Z\equiv0$. For $n\ge1$, let $Y_n$ rise linearly from zero
at $a_n=1-2^{-n}$ to one at time $1$, remaining constant on
either side. Take $\K=\{Z,Y_1,\ldots,Y_N\}$, $N\ge1$, or
$\K=\{Z\}\cup\{Y_n:n\ge1\}$. Continuity gives $\past$ in both.

If $X(t)=0$, then $X\equiv_t Z$. The rivals at $t$ are the
allowed rises with $a_n<t$. Since $Z\equiv_sY_n$ exactly when
$s\le a_n$,
\[
 A_h(X,t)\quad\Longleftrightarrow\quad
 a_n<t-h\ \text{ for every allowed rise with }a_n<t.
\]
If $X=Y_n$ and $t>a_n$, the rival $Z$ forces $t-h>a_n$.
This suffices. The record then includes a reading $y\in(0,1)$
at some time $u$, which identifies $a_n$ via $a_n=(u-y)/(1-y)$.
Thus $g_{Y_n}(t)=t-a_n$ for $t>a_n$. In particular,
$g_{Y_n}(1)=2^{-n}$.

With $N$ rises, $g_Z(1)=2^{-N}$. This lead \emph{fails}, since
the last rise still fits the record through $a_N$.

With all rises allowed, $a_n\uparrow1$ gives $V_{\K}(Z;s,1)=\{0,1\}$
for every $s<1$, so $g_Z(1)=0$. For $t>1$, however, $g_Z(t)=t-1$
and this lead \emph{works}. The record of $Z$ through $1$ rules
out every rise, and no record ending earlier does.

\smallskip\noindent\textbf{The two curves (Section~\ref{sec:second}).}
Take $\K=\{Z,f\}$, where
\begin{equation}\label{eq:departure}
 f(u)=\begin{cases}
  0 & (u\le0),\\
  e^{-1/u} & (u>0).
 \end{cases}
\end{equation}
For $u>0$, repeated differentiation gives
$f^{(n)}(u)=e^{-1/u}P_n(1/u)$ with $P_n$ a polynomial. Each expression
is $o(u)$ as $u\downarrow0$. The difference quotients at zero
therefore give $f^{(n)}(0)=0$ by induction. Thus $f$ is smooth.

For $t\le0$ every lead works.
For $t>0$ a lead works precisely when $t-h>0$. In particular,
$h=t/2$ works for both histories and $h=t$ fails for both.
This is uniformity over histories without strong predetermination.

\smallskip\noindent\textbf{The timer (Section~\ref{sec:clock}).}
With $a_n$ and $Y_n$ as above, let $\K$ consist of the histories
\[
 X_{n,i}(u)=(iY_n(u),u-a_n),\qquad n\ge1,\quad i\in\{0,1\}.
\]
We encode the two phases of the timer by a signed reading,
negative before the bell and positive afterwards. One reading
at a known instant determines $n$ and all future timer readings.
For $t\le a_n$ the height is zero for both values of $i$.
For $t>a_n$ we also need $i$, which the height record reveals
exactly when $t-h>a_n$. Thus
\[
 g_{X_{n,i}}(t)=
 \begin{cases}
  +\infty & (t\le a_n),\\
  t-a_n & (t>a_n).
 \end{cases}
\]
No finite endpoint here is attained. We have predetermination,
but at $t=1$ the gaps $1-a_n=2^{-n}$ tend to zero, so no
positive lead works for all histories.

This is the only such instant. For $t<1$ only finitely many
$a_n$ precede $t$, so the gaps are bounded away from zero.
For $t>1$ every gap exceeds $t-1$, so $h=t-1$ works for all histories.

\smallskip\noindent\textbf{The timer and the pointer (Section~\ref{sec:memory}).}
Let $\K$ consist of all histories
\[
 W_{a,i}(u)=(i f(u-a),u-a),\qquad a\in\R,\quad i\in\{0,1\}.
\]
Here $a$ is the time of the bell and $f$ is given by~\eqref{eq:departure}.
The class is translation invariant since
$W_{a,i}(u+b)=W_{a-b,i}(u)$. Again the gap is infinite
for $t\le a$ and equals $t-a$ for $t>a$. We still have
predetermination. But now $a$ can approach any $t$ from below,
so at no instant does a positive lead work for all histories.

For Sapire's law-based determination by an \emph{instantaneous}
state~\cite[p.~479]{sapire}, fix $X=W_{a,i}$. For $s<t$,
\[
 \bigl[\forall Y\in\K\;\bigl(Y(s)=X(s)\Rightarrow Y(t)=X(t)\bigr)\bigr]
 \quad\Longleftrightarrow\quad t\le a\ \text{or}\ a<s .
\]
Indeed the timer at $s$ fixes $a$, and the pointer distinguishes
the two histories with this $a$ exactly when $s>a$.
Each of the intervals $(-\infty,a]$ and $(a,\infty)$ has no
first instant. Thus (P$''$), (I) and (II) hold, but no chain
from the second interval reaches the first, so (III) fails.

\subsection{The pointer and the dome allow any waiting time}\label{app:evolution}

\begin{proposition}[Departure after an arbitrary wait]\label{prop:wait}
Let $\K$ consist of the differentiable solutions $X:\R\to[0,1]$
of the law in Section~\ref{sec:demon},
\[
 \dot X=F(X),\qquad F(0)=F(1)=0,\qquad F(x)=x(\log x)^2\quad(0<x<1).
\]
The only solutions are $Z\equiv0$, $U\equiv1$ and the translates
$f_a(u)=f(u-a)$ of the function in~\eqref{eq:departure}, $a\in\R$.
The class satisfies $\past$, with
\[
 g_Z(t)=0,\qquad g_U(t)=+\infty,\qquad g_{f_a}(t)=\max\{0,t-a\}.
\]
\end{proposition}
\begin{proof}
For $u>0$, $f'(u)=f(u)/u^2=F(f(u))$. For $u\le0$,
$f'(u)=0=F(0)$. Thus $f$, its translates and both constants
$Z,U$ solve the equation.

Conversely, $F\ge0$ makes every solution nondecreasing. Unless
$X=Z$ or $X=U$, the set $I=\{u:0<X(u)<1\}$ is a nonempty open
interval. For $0<x<1$ put $T(x)=-1/\log x$. Since $T'(x)F(x)=1$,
we have $(T\circ X)'=1$ on $I$. Thus for some $a\in\R$,
\[
 T(X(u))=u-a>0,\qquad X(u)=f_a(u)\qquad(u\in I).
\]
In particular $I\subseteq(a,\infty)$. A finite endpoint $b>a$ of $I$
would satisfy $X(b)=f_a(b)\in(0,1)$ by continuity, a contradiction.
Hence $I=(a,\infty)$. Continuity gives $X(a)=0$, and monotonicity
gives $X(u)=0$ for $u<a$.

All solutions are continuous, so $\past$ holds. For $s<b<t$,
$Z$ and $f_b$ agree through $s$ and differ at $t$. Thus no record
of zeros through $s<t$ settles the value at $t$. This gives
$g_Z(t)=0$ for all $t$ and $g_{f_a}(t)=0$ for $t\le a$.

At an interior position $x$, $T(x)$ is the time since departure.
A reading $x$ at time $s$ therefore gives $a=s-T(x)$. For $t>a$
a lead $h$ works on $f_a$ exactly when $t-h>a$, since a record
ending at or before $a$ still fits $Z$. A reading of one identifies $U$.
\end{proof}

\smallskip\noindent\textbf{Norton's dome (Section~\ref{sec:closing}).}
Fix a radial direction and measure $r$ along the surface from the summit.
We use Norton's equation $\ddot r=\sqrt r$~\cite[eqs.~(2)--(4)]{norton2008}
as an idealized law for all $r\ge0$. Every classical solution
has continuous state $(r,\dot r)$, so $\past$ holds.

With $v_+=\max\{v,0\}$, both $r\equiv0$ and $r_a(u)=(u-a)_+^4/144$
solve the equation. Indeed, $\ddot r_a(u)=(u-a)_+^2/12=\sqrt{r_a(u)}$
even at $u=a$. For $s<t$, choose $a\in(s,t)$ close to $t$.
The histories agree through $s$ and differ at $t$ while the
particle is still near the summit.

\subsection{Strong predetermination as deterministic evolution}\label{app:state}

The enlarged state in Section~\ref{sec:memory} may include the
time $s$ and anything determined by the record through $s$.
For a differentiable path this includes the velocity, obtained
from the left. The timer in Section~\ref{sec:clock} is part of
the original state. Its setting cannot in general be recovered
from the height record, since the glass can stay on the table
forever at any setting.

\begin{proposition}[Evolution from past data]\label{prop:semiflow}
Strong predetermination holds if and only if there exist a set
$\Sigma$, state maps $\sigma_s:\K\to\Sigma$ $(s\in\R)$, a readout
$R:\Sigma\to S$ and evolution maps $\Phi_h:\Sigma\to\Sigma$ $(h\ge0)$
such that for all $s\in\R$, $h\ge0$ and $X,Y\in\K$,
\begin{align*}
 X\equiv_sY&\ \Longrightarrow\ \sigma_s(X)=\sigma_s(Y),\\
 R(\sigma_s(X))&=X(s),\\
 \Phi_h(\sigma_s(X))&=\sigma_{s+h}(X).
\end{align*}
On the realized states $\bigcup_{s\in\R}\sigma_s(\K)$, $\Phi_0$
is the identity and $\Phi_{h+k}=\Phi_h\circ\Phi_k$ for $h,k\ge0$.
\end{proposition}
\begin{proof}
Given such maps, suppose $X\equiv_sY$. Then $\sigma_s(X)=\sigma_s(Y)$.
Applying $R\circ\Phi_h$ gives $X(s+h)=Y(s+h)$ for every $h\ge0$.
This is strong predetermination by Proposition~\ref{prop:gap}.

Conversely, assume strong predetermination. Take the record itself
as the state,
\[
 \sigma_s(X)=(s,X|_{(-\infty,s]}),\qquad
 \Sigma=\{\sigma_s(X):s\in\R,\ X\in\K\}.
\]
Set $R(\sigma_s(X))=X(s)$ and $\Phi_h(\sigma_s(X))=\sigma_{s+h}(X)$.
The record gives $s$ and, by Proposition~\ref{prop:gap}, has a unique
continuation. Hence both maps are well defined and all three
conditions hold.

In any such representation the third condition gives
$\Phi_0(\sigma_s(X))=\sigma_s(X)$ and
\[
 \Phi_h(\Phi_k(\sigma_s(X)))=\Phi_h(\sigma_{s+k}(X))
 =\sigma_{s+k+h}(X)=\Phi_{h+k}(\sigma_s(X)).\qedhere
\]
\end{proof}

The proposition assumes neither continuity of the maps nor a
bound on memory. The first condition is essential. Without it
we could include the future in the state for \emph{any} class
$\K$ by taking $\Sigma=\R\times\K$, $\sigma_s(X)=(s,X)$,
$R(s,X)=X(s)$ and $\Phi_h(s,X)=(s+h,X)$.

\subsection{A smooth bump can prescribe any one future value}\label{app:classes}

\begin{proposition}[Continuous and smooth histories]\label{prop:smooth}
For $\K=C(\R,\R)$ or $\K=C^\infty(\R,\R)$, we have $\valset=\R$
for every $X\in\K$ and $s<t$. Both classes exhibit gapless determinism.
In the smooth case the strict past of $s$ also determines every
derivative at $s$.
\end{proposition}
\begin{proof}
Fix $s<t$ and prescribe $b\in\R$ at $t$. For any $0<r<t-s$
we can confine the change to $[t-r,t+r]$.
With $f$ from~\eqref{eq:departure}, put
\[
 \psi(u)=\frac{f(r^2-(u-t)^2)}{f(r^2)},\qquad
 Y=X+(b-X(t))\psi .
\]
The smooth bump $\psi$ vanishes outside $[t-r,t+r]$ and has
maximum $\psi(t)=1$. Hence $Y\in\K$, $Y\equiv_sX$ and $Y(t)=b$.
Continuity gives $\past$, yet no positive lead works.

If two smooth histories agree on $(-\infty,s)$, so do their
derivatives of every order. By continuity these derivatives
agree at $s$ as well.
\end{proof}

\subsection{The Denjoy--Carleman alternative for prediction}\label{app:dc}

Let $M=(M_n)_{n\ge0}$ be positive and log-convex, with $M_0=1$ and
$M_n^{1/n}\to\infty$. A smooth function $X:\R\to\R$ belongs to the
Roumieu class $\mathcal E^{\{M\}}(\R)$ if for every compact interval
$I$ there are constants $C,\rho>0$ such that
\[
 \sup_{u\in I}|X^{(n)}(u)|\le C\rho^n M_n\qquad(n\ge0).
\]
The constants may depend on $X$ and $I$. One pair must serve for all $n$.
Replacing $M_n$ by $d^nM_n$ for a fixed $d>0$ merely rescales $\rho$
and divides each ratio $M_{n-1}/M_n$ by $d$. We may therefore assume
$M_1\ge1$ as in~\cite[Definition~2.2]{rainer}.

For $M_n=n!$ we recover the real analytic functions. Taylor's
remainder tends to zero for increments of magnitude less than
$1/\rho$ within $I$. Conversely, Cauchy estimates for local
holomorphic extensions give the bounds on a finite cover of $I$.

\begin{proposition}[The quasianalyticity boundary]\label{prop:dc}
Let $\K$ be the full class $\mathcal E^{\{M\}}(\R)$. For every
$X\in\K$ and $s<t$,
\[
 \valset=
 \begin{cases}
  \{X(t)\} & \text{if }\ \sum_{n\ge1} M_{n-1}/M_n=\infty,\\[2pt]
  \R       & \text{if }\ \sum_{n\ge1} M_{n-1}/M_n<\infty .
 \end{cases}
\]
If the series diverges, we have strong predetermination. Indeed,
the value and all derivatives at a single point determine the
entire history. If the series converges, we have gapless determinism.
\end{proposition}
\begin{proof}
The class $\K$ is closed under linear combinations and affine
changes of argument by the triangle inequality and the chain
rule. It is also closed under products. Indeed, log-convexity
and $M_0=1$ give $M_jM_{n-j}\le M_n$. If $X,Y$ have bounds
$(C,\rho),(D,\sigma)$ on $I$, Leibniz's rule gives
\[
 \sup_I |(XY)^{(n)}|
 \le CD\sum_{j=0}^n \binom nj \rho^j\sigma^{n-j}M_jM_{n-j}
 \le CD(\rho+\sigma)^n M_n .
\]

\emph{Reflection (Section~\ref{sec:rates}).}
In any translation-invariant algebra of continuous real functions
closed under time reversal, unique continuation fails exactly
when the algebra contains a bump. Indeed, a bump and zero agree
before the bump begins. Conversely, if $X\equiv_sY$ but
$X(t)\ne Y(t)$, put $H=X-Y$. Then $B(u)=H(u)H(2t-u)$ belongs
to the algebra, vanishes outside $[s,2t-s]$ and satisfies
$B(t)=H(t)^2>0$.

In $\K$ we can translate and rescale a bump to have value one
at $t$ and support in $(s,\infty)$. Adding multiples of it to $X$ gives
any value at $t$ while preserving the record through $s$.
Continuity gives $\past$.

If the series diverges,
the Denjoy--Carleman theorem~\cite[Theorem~3.6]{rainer} gives
quasianalyticity. If $X-Y$ and all its derivatives vanish at
one point, then $X=Y$. In particular, no nonzero member of
$\K$ has compact support.

If the series converges, a cutoff in
$\mathcal E^{\{M\}}((-1,1))$ equal to one near zero and compactly
supported in $(-1,1)$ exists by~\cite[Corollary~3.12]{rainer}.
Its extension by zero belongs to $\K$.
\end{proof}

The divergence criterion is equivalent to
$\sum_{n\ge1}M_n^{-1/n}=\infty$~\cite[Remark~3.9]{rainer}.
See also~\cite{rudin,hormander}. For $M_n=(n!)^\alpha$, $\alpha\ge1$,
the series of ratios is $\sum_{n\ge1}n^{-\alpha}$. At $\alpha=1$ the
past fixes the entire future. For every $\alpha>1$ it leaves every
later value open.

Uniqueness passes to every subclass. In the convergent case,
additional laws may rule out the local changes used above.

\smallskip\noindent\textbf{The linear case.}
In any translation-invariant linear subspace of $C(\R,\R)$,
either every past has a unique continuation or every later
value is possible after every past. Subtracting $X$ shows that
$A_h(X,t)$ is equivalent to $A_h(0,t)$. A lead that works once
therefore works for all histories at that instant, hence everywhere
by Proposition~\ref{prop:gap}. If no lead ever works, then for
each $s<t$ some $H$ vanishes through $s$ but not at $t$.
As $c$ ranges over $\R$, $X+cH$ takes every value at $t$.

\subsection{No finite record tells us whether a smooth signal is periodic}\label{app:data}

\begin{proposition}[Identical records, opposite gaps]\label{prop:records}
Write $\mathcal C=C^\infty(\R,\R)$ and let $\mathcal P,\mathcal A$
denote the classes of periodic and nonperiodic signals in $\mathcal C$.
Periods are unrestricted. On every bounded interval $I$,
\[
 \mathcal P|_I=\mathcal A|_I=\mathcal C|_I .
\]
For any $a\le s<t$, $X\in\mathcal C$ and $v\in\R$, each class
contains a signal agreeing with $X$ on $[a,s]$ and taking
the value $v$ at $t$.

For $s<t$, the entire record through $s$ gives
\[
 V_{\mathcal P}(X;s,t)=\{X(t)\}\quad(X\in\mathcal P),\qquad
 V_{\mathcal A}(X;s,t)=\R\quad(X\in\mathcal A).
\]
Thus $g_X(t)$ is everywhere infinite on $\mathcal P$ and everywhere
zero on $\mathcal A$.
\end{proposition}
\begin{proof}
With $f$ from~\eqref{eq:departure}, put $c(u)=f(1-u)/(f(u)+f(1-u))$.
This smooth cutoff equals one for $u\le0$ and zero for $u\ge1$.
To preserve $H\in\mathcal C$ on $(-\infty,b]$, multiply $H(u)$
by $c(u-b)$. For $[a,b]$, multiply also by $c(a-u)$.
In either case add a nonzero smooth bump supported in $(b+1,b+2)$.
The result is nonperiodic, being eventually zero but not identically
zero. In the bounded case it has compact support. Repeat a segment
containing both $[a,b]$ and the support in its interior.
The copies join smoothly, proving the first assertion.

Given $a\le s<t$ and $v$, take $H\equiv_sX$ with $H(t)=v$
by Proposition~\ref{prop:smooth}. Preserve $H$ on $[a,t]$
to obtain both kinds of signal, or on $(-\infty,t]$ to retain
the entire past in the nonperiodic case.

Now let $X,Y$ have periods $0<p\le q$ and agree on $[s-p-q,s]$.
For $s<t\le s+p$, take the two steps of
Section~\ref{sec:observation} in opposite orders.
\[
\begin{aligned}
 X(t)&=X(t-p)=Y(t-p)=Y(t-p-q),\\
 Y(t)&=Y(t-q)=X(t-q)=X(t-q-p).
\end{aligned}
\]
All three times $t-p,t-q,t-p-q$ lie in the common record.
Thus $X(t)=Y(t)$. Agreement extends by $p$ and, by repetition,
forever. Continuity gives $\past$ in both classes.
\end{proof}

Fix $X\in\mathcal P$ and $s<t$. For \emph{each} periodic rival
$Y$ at $t$, some finite record of $X$ ending at $s$ rules out $Y$.
No such record rules them \emph{all} out.

\smallskip\noindent\textbf{A bound on the period (Section~\ref{sec:closing}).}
If each signal has a period at most $T$, a record of length
$2T$ fixes the future since $p+q\le2T$. No shorter length works
in general. For $L<2T$, centre a smooth pulse at the midpoint
of a record of length $L$. Repeat it with period $p$ in one
signal and $q$ in the other, where $L/2<p<q\le T$. Make the
pulse so narrow that only the central copy appears in either
record. The next pulses arrive at different times.
For sharp bounds with prescribed periods see Fine and Wilf~\cite{finewilf}.

\begin{proposition}[At any positive risk level, a finite interval suffices for each pair but none for all]\label{prop:test}
Give $\mathcal C$ the topology of locally uniform convergence
of all derivatives, including order zero. Let $\mu,\nu$ be
Borel probability measures on $\mathcal C$ with
$\mu(\mathcal P)=\nu(\mathcal A)=1$.

For each such pair and each $0<\varepsilon<1$ there are
a tolerance $\delta>0$ and a deterministic test for periodicity
using finitely many questions of the form
``Is the reading at $t_i$ above $a_i$?''
Under each measure, with probability greater than $1-\varepsilon$,
the test is correct for every choice of measurement errors of
magnitude at most $\delta$.

No bounded interval suffices for all pairs. For any such interval
there are $\mu,\nu$ as above that assign probability one to the
same record, even with exact readings throughout.
\end{proposition}
\begin{proof}
Signals with a period in $[1/n,n]$ form a closed set. For a
convergent sequence of such signals we can pass to a subsequence
along which the periods converge. Local uniform convergence makes
their limit a period of the limiting signal.
Taking the union over $n\ge1$ gives $\mathcal P$, so both
classes are Borel.

The map $X\mapsto(X,X',X'',\ldots)$ embeds $\mathcal C$ in
$C(\R)^{\mathbb N_0}$ with locally uniform convergence in each
coordinate. Its image is closed by the fundamental theorem of
calculus, so $\mathcal C$ is Polish. By inner regularity choose
compact $K\subset\mathcal P$ and $L\subset\mathcal A$ with
$\mu(K),\nu(L)>1-\varepsilon$.

For each $(X,Y)\in K\times L$, choose a rational $t$ with
$X(t)\ne Y(t)$ and a rational mark strictly between the readings.
For some $r>0$ the readings lie on opposite sides, each more
than $r$ from the mark. By continuity of evaluation this holds
throughout a neighbourhood of $(X,Y)$.

Take a finite subcover of $K\times L$ and set $\delta=\min_i r_i$.
Even with errors of at most $\delta$, each pair gives opposite
answers to at least one of the selected questions.
Declare the signal periodic exactly when some $X\in K$ can give
the observed answers within the tolerance. This is correct on
$K\cup L$.

On any bounded interval some $X\in\mathcal P$ and $Y\in\mathcal A$
agree by Proposition~\ref{prop:records}. For the point masses at
$X,Y$ any deterministic rule is certainly wrong under one measure.
\end{proof}

\begin{proof}[Second proof of the first assertion]
The sets $\{X:X(t)>a\}$, $t,a\in\mathbb Q$, generate the Borel
$\sigma$-algebra. Indeed, they make all readings at rational times
measurable, hence also all derivatives there by difference
quotients. The defining seminorms are suprema over rational
points, and the topology is second countable.

Put $\lambda=\mu+\nu$. By Halmos's approximation
theorem~\cite[\S13, Theorem~D]{halmos} there is a finite Boolean
combination $B$ of these sets with
$\mu(B^c)+\nu(B)=\lambda(\mathcal P\triangle B)<\varepsilon/2$.
With exact readings, declare the signal periodic if and only
if it belongs to $B$.

Now raise each mark $a_i$ by a rational $\delta>0$. With errors of at most
$\delta$, the new answer can differ from the original exact
answer only if $a_i<X(t_i)\le a_i+2\delta$. Let $E_\delta$
be the union of these finitely many sets. Since
$E_\delta\downarrow\varnothing$ as $\delta\downarrow0$, choose
$\delta$ with $\lambda(E_\delta)<\varepsilon/2$.
The same Boolean rule can now fail only on
$E_\delta\cup(\mathcal P\triangle B)$, a set of
$\lambda$-measure less than $\varepsilon$.
\end{proof}

\noindent\textbf{One list for all pairs.}
Enumerate the questions with rational times and marks once
and for all. In either proof a finite initial segment contains
all the questions needed. The test can ignore the other answers.
Only the length of the segment, the tolerance and the rule
need depend on $\mu,\nu,\varepsilon$.
For a related convergence theorem see Schervish and
Seidenfeld~\cite[Theorem~2]{ss}.

\clearpage
\normalsize
\phantomsection
\addcontentsline{toc}{section}{References}
\fontsize{9.2}{10.2}\selectfont

\end{document}